\documentclass[11pt,reqno]{amsart}
\ifdefined\pdftrailerid\pdftrailerid{}\fi
\usepackage[margin=1in]{geometry}
\usepackage{amsmath,amssymb,amsthm,microtype}
\usepackage{xcolor}
\definecolor{citationblue}{RGB}{0,0,255}
\definecolor{navigationred}{RGB}{255,0,0}
\usepackage[colorlinks=true,linkcolor=navigationred,citecolor=citationblue,urlcolor=citationblue]{hyperref}
\newtheorem{theorem}{Theorem}[section]
\newtheorem{proposition}[theorem]{Proposition}
\newtheorem{lemma}[theorem]{Lemma}
\newcommand{\Om}{\Omega}
\newcommand{\ip}[2]{\langle #1,#2\rangle}
\newcommand{\dd}{\,\mathrm d}
\newcommand{\ts}{\tfrac12}
\makeatletter
\renewcommand{\paragraph}{\@startsection{paragraph}{4}{\parindent}{.4\linespacing\@plus.5\linespacing}{-.5em}{\normalfont\bfseries}}
\makeatother
\title[A sharper lower bound for the sixth moment]{A sharper lower bound for the sixth moment\\of the Riemann zeta function}
\author{Qihang Wang}
\address{School of Mathematical Sciences, Peking University, Beijing 100871, China}
\email{2501110049@stu.pku.edu.cn}
\hypersetup{pdftitle={A sharper lower bound for the sixth moment of the Riemann zeta function},pdfauthor={Qihang Wang}}
\date{28 December 2026}
\begin{document}
\begin{abstract}
We prove unconditionally that the lower limit of the sixth moment of the Riemann zeta function on the critical line, normalized by $a_3T(\log T)^9/9!$, exceeds $41.80147951326357$. Here $a_3$ is the usual arithmetic factor and the conjectured limit is $42$. We use the same arithmetic estimates as in the first version. The new step is to exploit all ten ways of splitting six shifted values of Hardy's $Z$-function into two cubic products. For a short Dirichlet polynomial the projection inequality is asymptotically sharp. Positivity of the residual form then determines an entire row of pairings. Regrouping the six factors reduces the region where pairings remain unknown. A common translation of the shifts restricts the six logarithmic frequencies to the hyperplane on which their sum is $3$. On this hyperplane a polynomial identity reduces the remaining loss from $42$ to an integral of squares. We bound this integral with a degree-seventeen certificate in exact rational arithmetic.
\end{abstract}
\maketitle

\section{Introduction}\label{sec:intro}
For positive integers $k$, asymptotic formulas for the $2k$-th moment of the Riemann zeta function on the critical line are known unconditionally only for $k=1$ and $k=2$. For $k=3$, Conrey and Ghosh \cite{CG} conjectured that $R(T)\to42$ as $T\to\infty$, where
\[
 R(T)=\frac{9!}{a_3 T(\log T)^9}\int_0^T\left|\zeta\big(\ts+it\big)\right|^6\dd t,
 \qquad a_3=\prod_p(1-p^{-1})^4(1+4/p+1/p^2).
\]
Independent support for the constant $42$ came from random unitary matrix theory \cite{KS} and from heuristics for shifted moments and ternary additive divisor correlations \cite{CGon,CFKRS,CK,Ng}. Under the Riemann hypothesis, Harper \cite{Harper} sharpened Soundararajan's method \cite{Sound09} to give the upper bound $O(T(\log T)^9)$ for the sixth moment. Unconditional lower bounds of order $T(\log T)^{k^2}$ go back to Ramachandra \cite{Ram} and Heath-Brown \cite{HB} and are now known for all real $k>0$ \cite{RS,HS}.

How much of the constant $42$ can one recover from a fixed set of twisted mean-value estimates? We use the same estimates as in the first version of this paper. The improvement comes from comparing different groupings of six shifted factors before applying the projection bound.

\begin{theorem}\label{strong}
Unconditionally, $\displaystyle\liminf_{T\to\infty} R(T)>41.80147951326357$.
\end{theorem}

\paragraph{Earlier bounds and three projection regimes.}
Conrey and Ghosh \cite{CG84,CG92}, Soundararajan \cite{Sound95} and Page \cite{Page} obtained successive lower bounds using auxiliary Dirichlet polynomials. For background on twisted second and fourth moments see \cite{BCR,HY}. Durkan and Page \cite{DP} reached $34.4$ with two-piece amplifiers, and Fraccaro \cite{Fr} obtained $41.008$.

O'Neill, Kirkby, Astra and Fable \cite{OK} gave these pairings a transparent geometric form in the Weyl chamber $\Om=\{0<x<y<z<1\}$. A smooth cubic Dirichlet polynomial $P_f$ determines a profile $Hf\in L^2(\Om)$. The constant symbol has profile $h_1$ with $9!\int_\Om h_1^2=42$. The arithmetic estimates realize a dense set of profiles on a region $U$ of the chamber. At one height, orthogonal projection onto $L^2(U)$ recovers exactly $9!\int_U h_1^2$. This gives $41.6406$ on the region of \cite{OK}. For the enlarged region $U$ in Appendix~\ref{sec:region}, drawn from \cite{V1,V2}, the corresponding value is $41.660868\ldots$. The missing mass on $E=\Om\setminus U$ is about $0.33913$.

A second regime emerged in the \href{https://arxiv.org/abs/2612.15262v1}{first version} of this paper, which coupled ten nearby heights $t-\lambda_j/\log T$ through an algebraic identity $\sum_k Q_k(X)^2=\sum_j w_j X_j^6$ and projected each cubic form $Q_k$ onto $U$ to obtain $41.7623$. Applying the original forms of Lemma~\ref{pair} and Proposition~\ref{general-bound} on the same region $U$, Bronder \cite[Theorems 1.2 and 1.3]{Br} extended finite-height projection to sixteen heights to reach $41.77365$, and gave an upper bound of $41.929184$ for that class of finite-height certificates on $U$. Because every cubic form is still projected separately onto $U$, however, the unprojected set $E$ remains untouched.

In the third regime we use identities between the pairings themselves. Theorem~\ref{strong} recovers about $41.5\%$ of the missing single-height mass, closing about $12.3\%$ of the gap between the sixteen-height bound and $42$.

\paragraph{The six-variable mechanism.}
Write $X_j=Z(t-\lambda_j/\log T)$ for six shifted values of Hardy's real function $Z(t)=e^{i\theta(t)}\zeta(\ts+it)$, which satisfies $|Z(t)|=|\zeta(\ts+it)|$. Everything begins with the elementary identity
\[
 (X_1 X_2 X_3)(X_4 X_5 X_6)=(X_1 X_2 X_4)(X_3 X_5 X_6).
\]
Integrated against a smooth window, one sixfold product simultaneously represents $\binom63/2=10$ different inner products of cubic factors. Crucially, the random-matrix chamber pairing $\int_\Om H_a\overline{H_b}\dd p$ turns out to be symmetric in all six shifts as well (Lemma~\ref{model-sym}). Hence the defect between the physical and model sixfold integrals is invariant under all $6!$ permutations of the slots and under reflection.

Passing by Fourier inversion to the six normalized logarithmic frequencies $u_1,\dots,u_6$ (with the last three reflected), projection onto $U$ expresses positivity of the unprojected energy on $E=\Om\setminus U$ as asymptotic positive semidefiniteness of the quadratic form
\[
 \Big(\Re\ip{P_f}{P_f}_T-\int_\Om |Hf|^2\dd p\Big)+\int_E |Hf|^2\dd p\ge -o(1).
\]
Here $f$ is a fixed real smooth symbol of compact support, and the estimate holds on the scales selected in Section~\ref{sec:local}. If the support lies in $\sum u_i<1$, the polynomial has length below $T$. Its mean square matches the model by the short diagonal formula of Section~\ref{sec:tests}. Moreover $Hf$ vanishes on $E$, where $x+y+z>1$. The quadratic form above therefore tends to zero on $f$. Testing it on $f\pm t g$ determines the entire row of pairings against fixed real symbols $g$.

There is a second way to produce such a row. In a diagonal pairing of a product symbol, reflecting one factor interchanges its two slots. If two frequencies differ by more than $1/2$, write them as $a<b$ and the third as $c$. On a sufficiently small box we can reflect factors so that the new sum is near
\[
 a+(1-b)+\min(c,1-c)<1 .
\]
The original profile vanishes on $E$ because $z-x\le1/2$ there. Permuting the six slots now restricts the unknown pairings to the constraints in \eqref{support-new}. Their projection cuts two faces off $E$, leaving $E_*$.

A common translation of the shifts moves only the integration window. Integration by parts therefore lets us impose $\sum u_i=3$ up to a vanishing error. In the centered variables $X_i=4u_i-2$ this becomes $\sum X_i=0$. On this hyperplane even nonconstant terms can cancel under permutation averaging. For example,
\[
 \operatorname{Sym}\big((X_1+X_2+X_3)^2-\tfrac35(X_1^2+X_2^2+X_3^2)\big)=0 .
\]
Proposition~\ref{criterion} exploits this freedom in a weighted sum of products. Lemma~\ref{numerical} gives a degree-seventeen certificate with loss below $0.19852048673643$.

\paragraph{Organization of the paper.}
Sections~\ref{sec:tests} and \ref{sec:squares} prove the projection bound. Sections~\ref{sec:model}--\ref{sec:shrink} establish the symmetry, trace relation and reduction to $E_*$. Section~\ref{sec:cert} proves the theorem, and Section~\ref{sec:conclusion} locates the remaining loss. Appendices~\ref{app:pair} and~\ref{app:check} give the arithmetic and computational details. Appendix~\ref{sec:one} gives a separate conditional implication.

\section{What the arithmetic estimates give}\label{sec:tests}
A test polynomial will have two descriptions. Its coefficients
determine a sum at height $t$, and a function on the chamber
$\Om=\{p=(x,y,z):0<x<y<z<1\}$ describes its limiting pairings.

\subsection{From coefficients to profiles}
Let $L=\log T$, $s=\ts+it$, $p=(x,y,z)\in\Om$ and $Jp=(1-z,1-y,1-x)$. Chamber inner products use Lebesgue measure and are linear in the first argument. For $b\in C_c^\infty(\mathbb R^3)$ write
\[
 P_b(t)=\sum_{n_1,n_2,n_3\ge1} b\left(\frac{\log n_1}{L},\frac{\log n_2}{L},\frac{\log n_3}{L}\right)(n_1n_2n_3)^{-s}.
\]
Put $r=x+y+z$, the \emph{trace}. Its role is easiest to see in the
formula for the Schur profile \cite[(2), Lemma 6]{OK},
\[
 h_b(p)=\int_{u\in[0,1]^3} b(u)\kappa(p;u)\dd u_1\dd u_2,
 \qquad u_3=r-u_1-u_2 .
\]
The nonnegative kernel is
\[
 \kappa(p;u)=\big[\min(z,u_1+u_2-x)-\max(y,u_1+u_2-y,u_1,u_2)\big]_+ .
\]
Because $u_1+u_2+u_3=r$ throughout the domain of integration, multiplying $b(u)$ by a function of $\sum u_j$ simply multiplies $h_b(p)$ by that function evaluated at $r$. We also use the local differential inverse
\[
 h_{V\psi}=\psi,\qquad
 V=(\partial_2-\partial_1)(\partial_3-\partial_1)(\partial_3-\partial_2)
 \qquad(\psi\in C_c^\infty(\Om))
\]
of \cite[Lemma 53]{OK}. Differentiating the zero extension of $\psi$
does not enlarge its support.

The available tests cover the region $U$ of \cite[Proposition 3.3]{V2} up to boundary planes. Its complement consists of a region $N$ with $1<x+y+z<3/2$ and its reflection $JN$. We give the faces of $N$ in Appendix~\ref{sec:region}.

\subsection{A local sixth-moment estimate}\label{sec:local}
Only the lower limit of $R(T)$ enters the theorem. We can therefore choose the heights at which to control the sixth moment.
If the lower limit is infinite the theorem is immediate. Otherwise choose $\tau_n\to\infty$ realizing it. Fix $0<\eta<1/4$ and an integer $K\ge1$. For $1\le j\le K$ write $T=T_{n,j}=(1-\eta)2^{-j}\tau_n$ and $L=\log T$. A limit on a selected scale means $n\to\infty$ at fixed $j,\eta,K$. Put $\rho_0=\eta/100$, so that $[T-3\rho_0 T,2T+3\rho_0 T]\subset[0,\tau_n]$ on each scale. Positivity gives
\[
 \sup_{|a|\le3\rho_0 T}\int_T^{2T}|\zeta(\ts+i(t+a))|^6\dd t
 \le \int_0^{\tau_n}|\zeta(\ts+it)|^6\dd t\ll_{\eta,K} TL^9 .
\]

\paragraph{A common cutoff.} Fix $g_0\in C_c^\infty(\mathbb R)$
equal to one on a neighborhood of $[0,10]$. Write
$A_g(s)=\sum_{n\ge1}g(\log n/L)n^{-s}$. Then uniformly on the
padded interval,
\begin{equation}\label{long}
 A_{g_0}(s)=\zeta(s)+O_A(T^{-A})\qquad(A>0).
\end{equation}
In Mellin inversion extend $g_0(\log v/L)$ by one below $v=1$.
Move to $\Re z=-B$ for large fixed $B$. The derivative of the cutoff
is supported on $v\ge T^{10}$, so integration by parts gives
$T^{-10B}$ and rapid vertical decay there. The functional equation
costs $O_B((1+|t+\Im z|)^B)$. The poles at $0$ and $1-s$ contribute
$\zeta(s)$ and a rapidly decreasing error, respectively.

\subsection{The common pairing}
Fix a nonnegative $\Phi\in C_c^\infty((1,2))$ with positive integral. For functions of the height put
\[
 \ip{F}{A}_T=
 \frac{\int F(t)\overline{A(t)}\,\Phi(t/T)\dd t}{a_3TL^9\int\Phi}.
\]
For a triple $\alpha=(\lambda_1,\lambda_2,\lambda_3)$ of fixed real shifts, write
\[
 M_\alpha(t)=\prod_{j=1}^3 Z(t-\lambda_j/L),\qquad
 S_\alpha(t)=e^{-3i\theta(t)}M_\alpha(t),
\]
where $Z(t)=e^{i\theta(t)}\zeta(s)$ with the usual Riemann--Siegel phase \cite{Ivic}. Removing the same phase from every cubic preserves the squared modulus of every linear combination. By \eqref{long} and Stirling's formula,
$S_\alpha=P_{b_\alpha}+o(1)$ in the normalized norm, where
$b_\alpha(u)=\prod_j g_0(u_j)e^{i\lambda_j(u_j-1/2)}$. Indeed
$\theta(t-\lambda/L)-\theta(t)=-\lambda/2+O_\lambda(1/L)$ and the
local sixth moment bounds the product in mean square by H\"older.
By \cite[Lemma 35]{OK} the profile $H_\alpha=h_{b_\alpha}$ is
\[
 H_\alpha(p)=\frac{\det[e^{i\lambda_j(p_k-1/2)}]_{j,k=1}^3}{\prod_{j<k}i(\lambda_k-\lambda_j)},
\]
with its continuous extension when shifts coincide. For equal shifts $H_{(\lambda,\lambda,\lambda)}=e^{i\lambda(x+y+z-3/2)}h_1$, where $h_1$ denotes the profile of the constant symbol on the cube.

\begin{lemma}\label{pair}
There is a common complex linear space of tests whose profiles vanish off $U$ and are dense in $L^2(U)$, identified with its zero extension in $L^2(\Omega)$. For fixed tests $A,B$ and each fixed triple $\alpha$, on every selected scale,
\[
 \ip{A}{B}_T\longrightarrow\ip{h_A}{h_B},\qquad
 \ip{S_\alpha}{A}_T\longrightarrow\ip{H_\alpha}{h_A}.
\]
\end{lemma}

Appendix~\ref{app:pair} verifies the lemma. We will also use
the short diagonal formula, combining the Montgomery--Vaughan mean value theorem \cite{MV} with the divisor diagonal evaluation \cite[Lemmas 17--20]{OK}: if $\operatorname{supp} b\subset\{\sum u_i<1\}$, then
$\|P_b\|_T^2\to\int_\Om |h_b|^2\dd p$. Here the integral covers
the whole chamber, since $h_b$ vanishes for $r\ge1$.

\section{Projecting cubic products}\label{sec:squares}
The point of a common test space is that we can combine cubics
before projecting them. This works for a finite sum of shifts and
also for a smooth average.

\begin{proposition}\label{general-bound}
Let $\sigma$ be a compactly supported finite complex measure on
$\mathbb R^3$ or a measure with Schwartz density. On each selected scale,
\[
 F=\int S_\alpha\dd\sigma(\alpha),\qquad
 h=\int H_\alpha\dd\sigma(\alpha)
 \quad\Longrightarrow\quad
 \liminf_{n\to\infty}\|F\|_T^2\ge\int_U |h|^2\dd p .
\]
\end{proposition}

\begin{proof}
Completing the square gives, for every test $A$,
\[
 \|F\|_T^2\ge 2\Re\ip{F}{A}_T-\|A\|_T^2
   \longrightarrow 2\Re\ip{h}{h_A}-\|h_A\|^2 .
\]
Indeed $\|S_\alpha\|_T$ is bounded for $|\alpha|_\infty\le\rho_0 TL$
by H\"older. Beyond this box the polynomial growth of zeta is absorbed
by rapid decay. Thus Lemma~\ref{pair} applies under the integral.
Take $h_A\to h\mathbf1_U$ in $L^2$.
\end{proof}

\paragraph{Returning to the full interval.}
Put $M_T=9!\|Z^3\|_T^2$. To prove $\liminf R(T)\ge C$ it suffices
to prove $\liminf_n M_{T_{n,j}}\ge C$ for every fixed window and
selected scale. Choose $0\le\Phi\le1$ with $\int\Phi>1-\epsilon$. The windows $[T_{n,j},2T_{n,j}]$, $1\le j\le K$, have disjoint interiors in $[0,\tau_n]$, and $\sum_jT_{n,j}=(1-\eta)(1-2^{-K})\tau_n$. Summing over them, using $\log T_{n,j}/\log \tau_n\to1$ at each fixed scale, yields
$\lim_{n\to\infty}R(\tau_n)\ge C(1-\epsilon)(1-\eta)(1-2^{-K})$. Let
$\epsilon,\eta\downarrow0$ and $K\to\infty$.

\paragraph{Finite sets of heights.}
Suppose real cubic forms satisfy $\sum_k Q_k(X)^2=\sum_j w_jX_j^6$
with $w_j\ge0$ and $W=\sum_j w_j>0$. Replace each monomial
$X_iX_jX_l$ in $Q_k$ by $H_{(\lambda_i,\lambda_j,\lambda_l)}$
to obtain $h_k$. Applying Proposition~\ref{general-bound} to each
form gives $\liminf R(T)\ge(9!/W)\sum_k\int_U|h_k|^2\dd p$.
Indeed, on substituting $X_j=Z(t-\lambda_j/L)$, translation by a
fixed shift changes the normalized sixth moment by $O(1/(TL))$
by smoothness of $\Phi$ and the local bound. Projecting each cubic form separately leaves the unprojected region $\Om\setminus U$ intact and is subject to a universal ceiling on $U$ \cite{Br}; to go further we work with the individual six-variable pairings before summing them.

\section{The symmetry of the model}\label{sec:model}
In the shifted-moment recipe \cite{CFKRS}, the leading correlation of six shifted zeta factors is symmetric in all six shifts. Our chamber model pairs two cubics by integrating their profiles over $\Om$, which singles out two triples. We verify directly that the resulting six-shift integral is independent of how the six entries are partitioned.

\begin{lemma}\label{model-sym}
For real triples $a,b$ the integral $\int_\Om H_a\overline{H_b}\dd p$
is symmetric in all six entries of $(a,b)$.
\end{lemma}

\begin{proof}
Write $z=ia$, $w=ib$, $t=(z,w)$ and
$D(t)=\prod_{j<k}(t_k-t_j)$. For distinct entries we claim
\[
 \int_\Om H_a\overline{H_b}\dd p
 =e^{-\sum_j t_j/2}
 \frac{\det[\,1,\ t_j,\ t_j^2,\ e^{t_j},\ t_j e^{t_j},\ t_j^2 e^{t_j}\,]_{j=1}^6}
      {D(t)} .
\]
The numerator and denominator both change sign on exchanging two entries, so the
quotient is symmetric. Continuity of the profiles handles collisions.

To prove the formula, integrate the product of the two alternants
over the cube and divide by $3!$. Expanding one determinant and
permuting the integration variables gives
\[
 \int_\Om H_a\overline{H_b}\dd p
 =\frac{e^{-\sum_j t_j/2}}{D(z)D(-w)}
    \det\!\left[\frac{e^{w_j}-e^{z_i}}{w_j-z_i}\right]_{j,i=1}^3 .
\]
Indeed each entry before extracting the exponentials is
$\int_0^1 e^{(z_i-w_j)x}\dd x$.

To combine the two Vandermondes we interpolate at $z_1,z_2,z_3$. In the six-row
determinant replace $1,X,X^2$ in both blocks by the Lagrange
basis $L_i(X)=P(X)/((X-z_i)P'(z_i))$, where
$P(X)=\prod_i(X-z_i)$. This divides the determinant by $D(z)^2$.
Subtract $e^{z_i}$ times column $i$ from column $i+3$.
The top blocks are now $I,0$ and the bottom right block is
\[
 \left[\frac{P(w_j)}{P'(z_i)}
           \frac{e^{w_j}-e^{z_i}}{w_j-z_i}\right]_{j,i=1}^3 .
\]
The formula follows from $\prod_i P'(z_i)=-D(z)^2$,
$D(-w)=-D(w)$ and $D(t)=D(z)D(w)\prod_j P(w_j)$.
\end{proof}

\paragraph{Normalization.}
The constant symbol has profile
$h_1(p)=(p_2-p_1)(p_3-p_1)(p_3-p_2)/2$. Since $|b_\alpha|=1$ on $[0,1]^3$ and $\kappa\ge0$, every exponential profile satisfies $|H_\alpha(p)|\le h_1(p)$ on $\Om$.
The same determinant integration with $1,x,x^2$ gives
\[
 9!\int_\Om h_1^2\dd p
   =\frac{9!}{4}\det\!\left[\frac1{i+j+1}\right]_{0\le i,j\le 2}=42.
\]
Thus extending the projection from $U$ to the full chamber
would give the conjectured constant as a lower bound.

\section{Six-variable pairings and the trace relation}\label{sec:defect}
We compare the physical and model sixfold products at finite height $T$ on each selected scale.
All symbols below are fixed as $T$ grows. Two properties drive the reduction:
we can permute or reflect the six slots without error, and we can impose one linear
relation on their frequencies at a cost of $o(1)$.

\subsection{A common Fourier representation}
In any dimension write
$b(u)=\int\widehat b(a)e^{ia\cdot(u-\mathbf1/2)}\dd a$.
For $a\in\mathbb R^6$ split into triples $a',a''$, put
\[
 F_T(a)=\frac{9!}{a_3 TL^9\int\Phi}
 \int\Phi(t/T)\prod_{j=1}^6Z(t-a_j/L)\dd t,\qquad
 F_0(a)=9!\int_\Om H_{a'}\overline{H_{a''}}\dd p .
\]
For real $b\in C_c^\infty(\mathbb R^6)$ measure the difference by
\[
 D_T(b)=\Re\int\widehat b(a)\big(F_T(a)-F_0(a)\big)\dd a .
\]
The six factors in $F_T$ are real and interchangeable.
For $F_0$ the symmetry is Lemma~\ref{model-sym}. Reversing the
columns in the alternant gives $H_{a'}(Jp)=\overline{H_{a'}(p)}$
(the two signs from reversal and conjugation cancel).
The change $p\mapsto Jp$ therefore shows $F_0$ is real.
Thus $D_T$ is unchanged by permutations or by $u\mapsto1-u$
(which conjugates $\widehat b$).

The model is bounded since $|H_{a'}|\le h_1$. For
$|a|_\infty\le\rho_0 TL$, H\"older and Section~\ref{sec:local}
bound $F_T$ uniformly. Outside this box, $T\ll |a|$ and polynomial
growth of zeta gives a bound $C(1+|a|)^m$ independent of $T$.
Consequently
\[
 |D_T(b)|\ll \int (1+|a|)^m|\widehat b(a)|\dd a .
\]
In particular, to prove $D_T(b)=o(1)$ for symbols supported on an
open set it suffices to check products of six smooth factors on
small boxes covering it. Partition the compact support, expand
each piece in a Fourier series on its box and multiply by separate
cutoffs equal to one on the piece. Real tensor sums then converge
with all derivatives on a fixed compact set, hence also in the
displayed bound by integration by parts.

\subsection{The trace relation}
Put $\ell(u)=\sum_j u_j-3$. We have
\begin{equation}\label{trace-rule}
 D_T(\ell b)=O_b((TL)^{-1}).
\end{equation}
Indeed $\widehat{\ell b}=i\sum_j\partial_{a_j}\widehat b$.
In $F_T(a+h\mathbf1)$ change variables to move $h$ into the
window, which becomes $\Phi(t/T+h/(TL))$. Its derivative at zero
is $\Phi'(t/T)/(TL)$, so the same bounds hold with an extra
factor $(TL)^{-1}$. In $F_0$ the two profiles acquire the same
phase $e^{ih(r-3/2)}$, which cancels. Integration by parts proves
\eqref{trace-rule}. Thus a test supported away from $\ell=0$
contributes $o(1)$, by applying the rule to $b/\ell$.

\subsection{Returning to cubics}
Write $x=(u_1,u_2,u_3)$, $y=(1-u_4,1-u_5,1-u_6)$ and $Hf=h_f$.
For real smooth compactly supported $f,g$ put
$K_T(f,g)=D_T(f(x)g(y))$. Interchanging the triples and reflecting
shows that $K_T$ is symmetric. We claim
\begin{equation}\label{pair-direct}
 K_T(f,g)=9!\left(\Re\ip{P_f}{P_g}_T-
                 \int_\Om Hf\,Hg\dd p\right)+o(1).
\end{equation}
In the centered transform, $1-u$ changes the sign of $u-1/2$.
Thus the two Fourier factors of $f(x)g(y)$ are $\widehat f(a')$ and
$\overline{\widehat g(a'')}$. For the model use Fourier inversion
in the profile formula. For the physical term the common phase in
$S_\alpha$ cancels, so it remains to see that
\[
 P_f=\int\widehat f(\alpha)S_\alpha\dd\alpha+o(1)
\]
in normalized norm. Choose an auxiliary cutoff $w$ as in
\eqref{long}, with plateau large enough to contain every nonnegative
coordinate of $\operatorname{supp} f$.
Fourier inversion in the finite sum gives exactly
\[
 P_f(t)=\int\widehat f(\alpha)e^{-i\sum_j\alpha_j/2}
             \prod_j A_w(s-i\alpha_j/L)\dd\alpha .
\]
For fixed $\alpha$ the phased product differs from $S_\alpha$
by $o(1)$ in norm by Section~\ref{sec:tests}. Both norms are bounded
throughout the padded box by \eqref{long} and H\"older. Outside,
the trivial bounds for the finite sums and zeta are polynomial in
$T+|\alpha|$, absorbed by the Fourier tail. This proves the claim.

Take $g_0$ real and symmetric about $1/2$, with the plateau of
Section~\ref{sec:tests}. Put $G_d(v)=\prod_{j=1}^d g_0(v_j)$.
Since $P_{G_3}=A_{g_0}^3$ and $HG_3=h_1$, we obtain
\begin{equation}\label{target}
 D_T(G_6)=K_T(G_3,G_3)=M_T-42+o(1).
\end{equation}

\section{Which pairings are already known?}\label{sec:shrink}
Write $E=\Om\setminus U$ up to null sets. For $A\subseteq\Om$ put
\[
 B_{T,A}(f,g)=K_T(f,g)+9!\int_A Hf\,Hg\dd p .
\]
For $A=E$, \eqref{pair-direct} and Proposition~\ref{general-bound}
with density $\widehat f$ give
\begin{equation}\label{bessel-new}
 \liminf_{n\to\infty} B_{T,E}(f,f)\ge0 .
\end{equation}
We will reduce the integral in this inequality in two steps.

\subsection{Two uses of positivity}
\emph{From a diagonal entry to a row.}
Suppose a symmetric form $B_T$ has bounded entries on fixed tests
and $\liminf B_T(g,g)\ge0$ for each such test. Then
\[
 B_T(f,f)=o(1)\quad\Longrightarrow\quad B_T(f,g)=o(1).
\]
For fixed $t>0$ both $B_T(f\pm t g,f\pm t g)$ are bounded below
by $-o(1)$. Taking the smaller of the two gives
\[
 2t|B_T(f,g)|\le B_T(f,f)+t^2 B_T(g,g)+o(1).
\]
Divide by $t$ and take the upper limit.
Now let $t\downarrow0$. In particular, if $K_T(f,f)=o(1)$ and
$Hf=0$ on $E$, then $K_T(f,g)=o(1)$ for all $g$ by \eqref{bessel-new}.

\emph{Deleting a patch.}
Suppose $\liminf B_{T,A}(g,g)\ge0$ for all $g$ and
$K_T(f,g)=o(1)$ whenever $f$ is supported in an open patch
$O\subset\Om$. For $\psi\in C_c^\infty(O)$ apply the inequality
to $g+V\psi$. Since $V\psi$ is supported in $O$ and $H(V\psi)=\psi$,
\[
 \liminf K_T(g,g)\ge-9!\int_A|Hg+\psi|^2\dd p .
\]
Now approximate $-Hg$ on $O$ in $L^2(O)$ by such $\psi$.
This replaces $A$ by $A\setminus O$. Only the model integral
is approximated, after taking the lower limit.

\subsection{The smaller region}
\begin{proposition}\label{prop:shrink}
In \eqref{bessel-new} one may replace $E$ by
\[
 E_*=\{p\in E:3p_1+r\ge3/2,\quad 3p_3+r\le9/2\},\qquad r=\sum p_j .
\]
\end{proposition}

\begin{proof}
We show that $D_T(b)=o(1)$ whenever the support of $b$ misses
the part of $\ell=0$ satisfying
\begin{equation}\label{support-new}
 1\le u_i+u_j+u_k\le2\quad(i,j,k\ \text{distinct}),\qquad
 |u_i-u_j|\le\tfrac12 .
\end{equation}
By Section~\ref{sec:defect} it suffices to work on small boxes.
We may permute any chosen three coordinates into the first triple.
Write $f$ for the product of the corresponding three factors.

\emph{Sums.}
If the three upper endpoints sum to less than one,
the short diagonal formula and \eqref{pair-direct} give
$K_T(f,f)=o(1)$. Also $Hf=0$ on $E$, where $1<r<2$
by Appendix~\ref{sec:region}. The whole row therefore tends to zero.
Reflection handles sums above two.

\emph{Distances.}
Suppose the triple contains $a<b$ with $b-a>1/2$.
Replace $b$ by $1-b$ and the third entry $c$ by $\min(c,1-c)$.
The new sum is at most $a+1-b+1/2<1$, also on a small enough box.
Reflecting a single factor $f_i$ in $K_T(f,f)$ only exchanges
$u_i$ and $u_{i+3}$ in $f_i(u_i)f_i(1-u_{i+3})$.
Thus the original diagonal is also $o(1)$.

To pass from this diagonal to the row we again need $Hf=0$ on $E$.
The kernel $\kappa(p;u)$ is positive only when all three coordinates of $u$ lie in $(p_1,p_3)$: indeed $\min(p_3,u_1+u_2-p_1)>\max(p_2,u_1+u_2-p_2,u_1,u_2)$ forces $p_1<u_1,u_2<p_3$ directly and $p_1<u_3<p_3$ through $u_3=r-u_1-u_2$. Now $p_3-p_1\le1/2$ on $E$ by Appendix~\ref{sec:region},
so no triple in the box contributes.

\emph{The two new faces.}
Because the local inverse $V$ preserves support inside an open patch $O\subset\Om$, deleting $O$ only requires testing $K_T(f,g)$ for $f$ supported in $O$. If the first triple $(u_1,u_2,u_3)=p$ lies in $\Om$ and $\ell=0$, the remaining
three entries have average $1-r/3$. By \eqref{support-new} this
must lie in $[p_3-1/2,p_1+1/2]$. These are precisely the two
inequalities defining $E_*$. On the open patch where either
fails all rows tend to zero, so we may delete it.
\end{proof}

\paragraph{Sharpness of $E_*$.}
The projection of the constraints in \eqref{support-new} on $\ell=0$, restricted to $E$, is precisely $E_*$ up to boundary planes. Indeed, for any $p\in E_*\cap N$ we have $1<r<3/2$, $p_1+p_2>1/2$ and $p_3-p_1<1/2$. Setting $u_4=u_5=u_6=a:=1-r/3\in(1/2,2/3)$ gives a six-tuple $(p_1,p_2,p_3,a,a,a)$ on $\ell=0$ whose pairwise distances are at most $1/2$ by definition of $E_*$, and whose triple sums all lie in $[1,2]$ since $p_1+p_2+a>1$, $p_1+2a>1$, $p_3+2a<(r-1/2)+(2-2r/3)=3/2+r/3<2$ and $p_2+p_3+a=1+2r/3-p_1<2$. Reflection extends this witness to $E_*\cap JN$.

\subsection{A weight without an endpoint singularity}
On the surviving triple-sum range $1\le\sum_{i=1}^3 x_i\le2$, the centered trace $S=4\sum_{i=1}^3 x_i-6$ lies in $[-2,2]$, so $4-S^2\ge0$ provides a natural quadratic weight. Put $X_i=4u_i-2$, $S=X_1+X_2+X_3$ and $s_p=4r-6$. For $c=0,1$,
\begin{equation}\label{weighted-new}
 \liminf D_T\big((4-S^2)^c f(x)f(y)\big)
 \ge -9!\int_{E_*}(4-s_p^2)^c|Hf|^2\dd p .
\end{equation}
The case $c=0$ is Proposition~\ref{prop:shrink}.
For $\epsilon>0$ choose a smooth $q$ equal to
$\sqrt{4-s^2+\epsilon}$ on a neighborhood of $[-2,2]$.
Apply the unweighted result to $q(4\sum x_i-6)f(x)$.
In the model the factor comes out as $q(s_p)$. In the second
slot of $D_T$ its argument is $S-4\ell$. Replacing this by $S$
costs $o(1)$ by \eqref{trace-rule}, since
\[
 q(S-4\ell)-q(S)=-4\ell\int_0^1 q'(S-4t\ell)\dd t .
\] The difference $q(S)^2-(4-S^2+\epsilon)$ vanishes near
$1\le\sum x_i\le2$, so its contribution is $o(1)$ by the sums
case of \eqref{support-new}.
Finally $D_T(f(x)f(y))$ is bounded, so letting $\epsilon\downarrow0$
after the lower limit proves the assertion.

\section{Bounding the loss from 42}\label{sec:cert}
Our target is $D_T(G_6)=M_T-42+o(1)$. Each application of
\eqref{weighted-new} gives a lower bound for one product of three-variable polynomials.
We want these products, after permutation and removal of the common
cutoff, to add up to one on the trace hyperplane.

\subsection{A criterion}
Write $\operatorname{Sym}$ for the average over all $6!$ permutations.
\begin{proposition}\label{criterion}
For each $c=0,1$ let $f_{cj}$ be a finite list of real polynomials in
three variables. Use the convention $f^\sharp(v)=f(4v-2\mathbf1)$.
If
\begin{equation}\label{unity}
 \operatorname{Sym}\sum_{c,j}(4-S^2)^c
    f_{cj}(X_1,X_2,X_3) f_{cj}(-X_4,-X_5,-X_6)=1
       \qquad\left(\sum_{i=1}^6 X_i=0\right),
\end{equation}
then
\begin{equation}\label{cost}
 \liminf_{T\to\infty}R(T)\ge
 42-9!\sum_{c,j}\int_{E_*}(4-s_p^2)^c|H f_{cj}^\sharp(p)|^2\dd p .
\end{equation}
\end{proposition}

\begin{proof}
Apply \eqref{weighted-new} with $f=G_3 f_{cj}^\sharp$.
The two cutoffs multiply to $G_6$ by reflection symmetry,
and $Hf=H f_{cj}^\sharp$ since $G_3=1$ on the cube.
In the second slot $4y_i-2=-X_{i+3}$. Thus the sum inside $D_T$,
after permutation averaging, is $G_6$ times the left side of
\eqref{unity}. The latter is $1+\ell P$ for a polynomial $P$,
by division by $\sum X_i=4\ell$.
By \eqref{trace-rule} the term $D_T(\ell G_6 P)$ tends to zero.
The lower limit of a finite sum is at least the sum of the lower limits. This gives the bound for $M_T$
by \eqref{target}. Sum the windows as in Section~\ref{sec:squares}.
\end{proof}

\paragraph{Why averaging helps.}
Here is a cancellation that uses permutations.
Write $m_2=\sum_{i=1}^3 X_i^2$. A random triple contains
each index with probability $1/2$ and each given pair with
probability $1/5$. Since $2\sum_{i<j}X_iX_j=-\sum_i X_i^2$,
\[
 \operatorname{Sym} S^2=\tfrac3{10}\sum_{i=1}^6X_i^2,\qquad
 \operatorname{Sym} m_2=\tfrac12\sum_{i=1}^6X_i^2 .
\]
In particular $\operatorname{Sym}(S^2-\tfrac35 m_2)=0$.
The square of the trace row can therefore be offset by a cross
term between the constant row and $m_2$. Such a cross term must
belong to a positive semidefinite block, which introduces further
squares. The certificate below enforces positivity and all the
coefficient identities simultaneously.

\subsection{The degree seventeen certificate}
Index the four blocks by $(c,e)$ in lexicographic order on $\{0,1\}^2$.
Let $v_{ce}$ list $X^\alpha$ for $\alpha_1\ge\alpha_2\ge\alpha_3\ge0$,
$|\alpha|\le17-c$, $|\alpha|\equiv e\bmod 2$. Use individual monomials, sorted by increasing total
degree, then decreasing lexicographic order. In a block put
$f_{cj}$ equal to the rows of $Bv_{ce}$ for a real matrix $B$.
Only $A=B^{\mathsf T}B$ enters \eqref{unity} and \eqref{cost}.

\begin{lemma}\label{numerical}
The four rational matrices in \texttt{degree17.json}, in the order
above, are positive definite and satisfy \eqref{unity}. For these
matrices the right side of \eqref{cost} lies strictly between
$41.80147951326357$ and $41.80147951326358$.
\end{lemma}

The ancillary directory \texttt{anc/search} contains the numerical search,
the original floating-point iterate and the rational recovery code.
CVXOPT returned status \texttt{unknown}. We use the iterate only as a
starting point and verify the corrected matrices directly. Appendix~\ref{app:check} checks the pivots,
reduces the identity modulo $\sum X_i$ and integrates the profiles
over $E_*$, all in rational arithmetic.

\begin{proof}[Proof of Theorem~\ref{strong}]
Factor each matrix from Lemma~\ref{numerical} as $B^{\mathsf T}B$.
The rows of the four vectors $Bv_{ce}$ then satisfy \eqref{unity}.
Proposition~\ref{criterion} gives a lower bound equal to the
certificate value, which strictly exceeds $41.80147951326357$.
\end{proof}

\newpage
\section{Concluding remarks}\label{sec:conclusion}
\paragraph{Where the loss remains.}
The two new faces in Proposition~\ref{prop:shrink} reduce the constant-symbol loss
$9!\int h_1^2\dd p$ from $0.33913$ on $E$ to $0.33220$ on $E_*$.
The degree-seventeen certificate reduces it further to $0.19852$.
To locate this second gain, let $C_i$ be the part of $E_*\cap N$ in the
$i$-th interval of Appendix~\ref{sec:region} together with its reflection.
Put $B_i=9!\int_{C_i} h_1^2\dd p$ and let $L_i$ be the loss in
\eqref{cost} restricted to $C_i$. The entries below are rounded
from exact integrals. The last column uses the unrounded values.
\[
\begin{array}{crrr}
 i & B_i & L_i & 100(1-L_i/B_i)\\ \hline
 1 & 0.00012048 & 0.00000069 & 99.4\\
 2 & 0.03111528 & 0.00050812 & 98.4\\
 3 & 0.01545528 & 0.00031736 & 97.9\\
 4 & 0.06766095 & 0.00128710 & 98.1\\
 5 & 0.21784801 & 0.19640722 & 9.8
\end{array}
\]
On the first four cells together the loss falls by $98.15\%$.
In the fifth cell, where $\sigma>50/121$ in the lower half
(equivalently $x+y>121/192$), the additional lower bound
$x\ge kf(\sigma)$ is vacuous. This one cell accounts for $98.9\%$
of the loss of this certificate.

\paragraph{What a larger test region would give.}
Suppose the pairings of Lemma~\ref{pair} become available on a larger
region $U'$ containing $U$. Write $W(p)$ for the sum of the weighted
squares in \eqref{cost}, including the factor $9!$.
Keeping the matrices fixed increases the right side of \eqref{cost} by
\[
 \int_{E_*\cap U'} W(p)\dd p .
\]
Indeed the vanishing rows from Section~\ref{sec:shrink} remain valid,
so we can perform the same deletion starting with $\Om\setminus U'$.
The integral is strictly positive if the added part of $E_*$ has
positive volume. The unweighted even block is positive definite and
its profile vector contains $h_1>0$ on $\Om$. The table suggests
looking for new pairings in the fifth cell. It gives no upper bound
on what a different polynomial certificate could recover there.

For higher moments the product of $2k$ shifted factors similarly admits
$\binom{2k}{k}/2$ partitions into two groups of size $k$.
Whether the requisite projection and short-polynomial identities can
be combined effectively in that setting remains open.

\appendix
\section{Proof of Lemma~\ref{pair}}\label{app:pair}
We check that the arithmetic constructions give complex pairings
with an arbitrary smooth cubic in the first slot. By \eqref{long}
and Section~\ref{sec:tests} this includes every $S_\alpha$, even
at repeated shifts.

\subsection{Local bounds for the auxiliary sums}\label{app:local}
The estimate in Section~\ref{sec:local} replaces Harper's bound \cite{Harper} in the auxiliary norms of \cite{OK}. Fix $g\in C_c^\infty(\mathbb R)$ and put $g_\xi(a)=g(a)e^{i\xi a}$, $A_f(s)=\sum_n f(\log n/L)n^{-s}$. Mellin inversion as in \cite[Lemma 31(i)]{OK} bounds the $L^6[T,2T]$ norm of $A_{g_\xi}$ by
\[
 \int_{\mathbb R} L|\widehat g(-\xi-Lv)|\,
 \|\zeta(\ts+i(\cdot+v))\|_{L^6[T,2T]}\,dv+O_A(T^{-A}).
\]
Here $\widehat g$ has the normalization in Section~\ref{sec:defect}.
Use $|\xi|\le\rho_0TL/8$. The Mellin pole contributes the displayed error by integration by parts since $|Lt-\xi|\gg TL$. For $|v|\le\rho_0 T$ use the local moment bound. Outside, $|\xi+Lv|\ge L|v|/2$ and rapid decay absorbs the polynomial growth of zeta. Thus $\|A_{g_\xi}\|_6\ll (TL^9)^{1/6}$ uniformly in this frequency range. Fixed spatial cutoffs, Fourier inversion and H\"older then give the uniform mean-square bound $\|P_b\|_T\ll_b 1$ for compactly supported smooth cubic symbols \cite[Lemma 31(ii)]{OK}.

The remaining replacements of global conditional moment bounds by the local estimate of Section~\ref{sec:local} follow \cite[Section 5]{V2}. In the marked-test error estimate \cite[Lemma 33]{OK}, the nontrivial range $|u|\le\sqrt T$ translates each of the three zetas by at most $\sqrt T/L$ in addition to the Mellin translation, within the padding. The physical reflection approximation \cite[Lemma 48]{OK} uses outer frequencies at most $T^{1/4}$.

Where the marked-test synthesis and Dirichlet-series inversion in \cite[Proposition 32 and Lemma 64]{OK} move a contour to $\Re z=r_0>0$, the reciprocal factor satisfies $|L/\zeta(1+z/L)|\ll_{r_0}(1+|z|)^2$. Use the Laurent expansion for $|z|\le\delta L$ and the absolutely convergent M\"obius series for $|z|>\delta L$, where $L\zeta(1+r_0/L)\ll_{r_0}L^2$.
The analytic continuation for the mixed patch in \cite[Proposition 91]{OK} is performed on the limiting kernel. The finite-height moment norms involve critical-line translations only. In simultaneous inversions divide the frequency cutoff among the finitely many translations.

\subsection{The complex four-shift kernel}
Fix a real smooth profile $\psi$ compactly supported on a direct patch. For $r<1$ take $P_{V\psi}$. Its pairing with an arbitrary smooth compact $P_b$ has limit $\ip{h_b}{\psi}$ by the short-side diagonal rule and the stable and arithmetic diagonal identities \cite[Lemmas 17--20]{OK}. For $x+y<1/2$ with $1<r<2$ use the same test. We give details of this second case since the statement of \cite[Proposition 22]{OK} specializes to a real projection.

The input needed here is the complex integral before the final specialization in that proof. With $\zeta(s)=\chi(s)\zeta(1-s)$, it is
\[
 \int\Phi(t/T)\chi(1-s)\prod_{j=1}^4\zeta(s+\sigma_j/L)
       \,\overline{A_f(s)A_g(s)}\,\dd t .
\]
For real $f,g$ its main term divided by $a_3TL^9\int\Phi$ is $\iint f(u)g(v)S(\boldsymbol\sigma;u,v)\,\dd u\,\dd v$. For complex weights replace $f(u)g(v)$ by its conjugate.

For product amplitudes $f(a_1)g(a_2)$ supported in a rectangle with upper endpoints satisfying $A+B=\kappa<1/2$, equations (15)--(17) of \cite{OK} bound the off-pole and nonprincipal terms by
\[
 O(T^{1/2+\delta+\epsilon+\kappa(1+\delta+\epsilon)})=o(T).
\]
Choose $\delta,\epsilon>0$ after fixing $\kappa$. The exponent at $(0,0)$ is $1/2+\kappa<1$. Thus the strict support margin absorbs both losses.

The principal residues before specialization give the kernel $S(\boldsymbol\sigma;a_1,a_2)$ for arbitrary fixed imaginary shifts. For distinct shifts the residue at the $j$-th pole contributes
\[
 \frac{e^{-\sigma_j}F_j(a_1)F_j(a_2)}
      {\prod_{i\ne j}(\sigma_i-\sigma_j)},\qquad
 \int_0^\infty e^{-vu} F_j(u)\dd u=\prod_{i\ne j}(v+\sigma_i)^{-1}
 \quad(\Re v>0).
\]
Summing the four contributions gives $S$. Enclosing the four poles in a common contour gives its limit at collisions.

\subsection{From rectangles to smooth weights}
Partition the support of a general two-variable amplitude into rectangles strictly inside $a_1+a_2<1/2$. On a slightly larger such rectangle use a Fourier series with compact one-dimensional cutoffs. Its coefficients are summable with every polynomial weight. A finite partial sum consists of admissible products. While the two modulation frequencies lie within a sufficiently small fixed multiple of $TL$, six-factor H\"older applied to the four zetas and two modulated factors gives $O(TL^9)$ per tensor. The normalized remainder is bounded by a constant times the absolute Fourier tail. Beyond the padded range trivial polynomial bounds are absorbed by rapid decay. Take the height limit first and then send the fixed frequency cutoff to infinity. This proves the unrestricted two-variable formula on the short support.

\subsection{Restoring the third factor}
To pass from four shifts to arbitrary cubic symbols, first take $c=V\psi$ real and $u\in(i\mathbb R)^3$ with distinct entries. Set
\[
 F_\beta(a_1,a_2)=\int c(a_1,a_2,a_3)e^{\beta(1-a_3)}\,da_3 .
\]
In the inversion of $\overline{P_c}$ on $\Re\beta=0$, the terms $(n_1n_2)^{-\bar s}$ carry the weight $F_\beta$. Write $\beta=iy$. For $|y|\le\sqrt T$ the third factor, initially a smoothly truncated Dirichlet sum, is $e^{-iy}\zeta(1-s-iy/L)+O_A(T^{-A})$ by \cite[Lemma 19 and proof of Proposition 78]{OK}.
For $|y|>\sqrt T$ the finite sum is polynomially bounded, so integration against $F_{iy}$ makes this discarded tail $O_B(T^{-B})$ for each fixed $B$. The functional equation introduces the phase
\[
 Q_y(t)=e^{-iy}\frac{\chi(1-s-iy/L)}{\chi(1-s)},\qquad
 |Q_y(t)|=1,\qquad |Q_y(t)-1|\ll |y|/L\quad(|y|\le L).
\]
The last estimate follows by integrating $2\theta'(t)=\log(t/(2\pi))+O(T^{-1})$ over the displacement $y/L$.

After six-factor H\"older, the normalized integrand with its Fourier weight is $O_A((1+|y|)^{-A})$ throughout $|y|\le\sqrt T$. The fourth zeta is translated by $y/L$ and the two polynomial factors use the reserved frequency padding. Hence replacing $Q_y$ by one costs $O(L^{-1})+O_A(L^{1-A})$ upon splitting at $|y|=L$. Thus the limiting normalized pairing with $\prod_j\zeta(s+u_j/L)$ is
\[
 \frac{1}{2\pi i}\int_{(0)}\iint F_\beta(a_1,a_2)
 S((u_1,u_2,u_3,\beta);a_1,a_2)\,da_1\,da_2\,d\beta .
\]
The spatial seminorms of $F_\beta$ decay faster than any power of $|\Im\beta|$ on bounded vertical strips. Move the limiting line to $\Re\beta=2r_0>0$ as in the proof of \cite[Proposition 78]{OK}. The summed residue kernel is entire in $\beta$ with polynomial growth on this strip (use its contour formula near collisions). Part (b) of the proof of Lemma~66 in \cite{OK} identifies the result with $\ip{h_{\exp(-u\cdot a)}}{h_c}$ since $a_1+a_2<1$ on the support.

For a general first symbol $b$ use the exact Fourier inversion
of $P_b$ in Section~\ref{sec:defect}. The argument there uses
only the local moment bound and \eqref{long}, and applies to complex
symbols by linearity. Since $P_c$ has bounded norm by
Appendix~\ref{app:local}, we can integrate the preceding limit
with $u=-i\lambda$. The collision planes have measure zero.
The phase $e^{-i\sum\lambda_j/2}$ centers the exponential profile,
so inversion gives $\ip{P_b}{P_c}_T\to\ip{h_b}{h_c}$
even for $b$ agreeing with a repeated-frequency exponential
on the cube.

\subsection{The other direct patches}
Two other constructions supply the required inner products.
\begin{itemize}
\item On the spread region, use the marked test $W_\psi$ of \cite[Definition 24]{OK}. In its coordinates $(r,k,x)$ the prescribed chamber profile is $\psi(r,k,x)$. On a compact patch its trace lies in a compact interval $I\subset(1,2)$. Cut the first symbol to $1<r<2$, using a cutoff equal to one near $I$. The removed log indices are separated from those of the witness, so their physical pairing vanishes asymptotically by the trace-separation estimate \cite[Lemma 50]{OK}. The model pairing is unchanged by the trace property of the Pieri kernel. The spread-region pairing formula \cite[Proposition 38]{OK} now applies to an arbitrary smooth first symbol, and the cubic approximation theorem \cite[Proposition 32]{OK} supplies a compact cubic representative of $W_\psi$ in normalized mean square.
\item On the balanced, factorable and mixed patches, the pairing formulas \cite[Propositions 58, 78 and 91]{OK} take a real second symbol $c=V\psi$ supported in the indicated patch and establish $\ip{P_b}{P_c}_T\to\ip{h_b}{\psi}$ for an arbitrary smooth first symbol $b$. For the enlarged lower caps, the final paragraph of \cite[Section 2.5]{V2} gives the full-line inversion and cross pairings with an arbitrary smooth cubic source. The arithmetic ranges and the localization of its norms are established in \cite[Proposition 3.3 and Section 5]{V2}.
\end{itemize}
These patches and their reflections cover $U$ up to null faces. Indeed, outside the extreme traces and the short pairs ($x+y<1/2$, or $y+z>3/2$ after reflection), $z-x>1/2$ gives $y<z-x$ or $1-y<z-x$, since the smaller of $y$ and $1-y$ is at most $1/2$. In the first case $x+y<z$. In the second apply $J$. The oriented point has $1<r<2$ and $k=x+y>1/2$, precisely the spread patch of \cite[Section 5]{OK}. Inside $z-x<1/2$ the remaining direct patches are those in the definition of $U$ and their reflections.

\subsection{Reflection}
Physical reflection $A\mapsto e^{-6i\theta(t)}\overline A$ is antiunitary and fixes every $S_\alpha$. On real compact cubic representatives, \cite[Lemmas 26 and 48]{OK} identify the reflected profile with composition by $J$. Anti-linearity supplies conjugation on their complex span. Column reversal in the centered alternant gives $H_\alpha(Jp)=\overline{H_\alpha(p)}$.

Each real direct generator has a compact real cubic representative up to $o(1)$ in normalized norm, by construction or \cite[Proposition 32]{OK}. Its reflection has one by \cite[Lemma 48]{OK}, applied only to those representatives inside $(0,1)^3$. If the second test is direct, replace the first by its representative and apply the pairing formula. Reverse slots if necessary. Write $\mathcal JA=e^{-6i\theta}\overline A$ and $\mathcal Kh=\overline{h\circ J}$. With the first slot linear, $\ip{\mathcal JA}{\mathcal JB}_T=\ip{B}{A}_T$ and
\[
 \ip{S_\alpha}{\mathcal JA}_T=\ip{A}{S_\alpha}_T
 \longrightarrow\ip{h_A}{H_\alpha}=\ip{H_\alpha}{\mathcal Kh_A}.
\]
Complex linear combinations now give both asserted limits. To obtain density, first partition a smooth target profile away from the null faces into functions compactly supported on single open patches, then synthesize each piece. Each profile has zero extension off its patch. Exhaustion of the patches gives the claimed closure in $L^2(\Omega)$.

\subsection{The boundary of the test region}\label{sec:region}
Define $U=\Om\setminus(N\cup JN)$ up to null boundary planes. To specify $N$, put $k=x+y$, $r=k+z$, $\sigma=2-1/k$. Start with $1<r<3/2$, $k>1/2$, $z-x<1/2$. Keep only points with $\sigma>67/490$ and $x\ge k f(\sigma)$, imposing also $x\le4k-2$ when $\sigma<1/4$. Here
\[
 f(s)=\begin{cases}
 (67-236s)/127&67/490<s<1/7,\\
 (391-469s)/1576&1/7<s<1/4,\\
 (301-375s)/1202&1/4<s<347/1219,\\
 (25-39s)/86&347/1219<s<50/121,\\
 0&s>50/121.
 \end{cases}
\]

Theorem 23 of \cite{OK} gives the starting lower-trace omission and its reflection. In the lower half write $\beta=x/k$. Ordering gives $\beta<1/2$, and $k-x<z<x+1/2$ gives $\beta>\sigma/4$. For $0<\sigma<1/10$ the older tests cover all marks. For $1/10<\sigma<1/7$ the level-averaged lower cap covers $\beta<g(\sigma)$ and the common-factor estimate covers $\beta>2\sigma$ \cite{V1,V2}. The successive formulas for $g$, with their upper endpoints, are
\[
\begin{array}{c|cccc}
 \text{upper endpoint}&2/19&106/859&1/8&1/7\\
 g(\sigma)&1-11\sigma/2&(162-947\sigma)/148&(134-772\sigma)/127&(67-236\sigma)/127 .
\end{array}
\]
On the first three open intervals $g(\sigma)>2\sigma$ even at the right-hand limit. On the fourth, $g(\sigma)=2\sigma$ at $67/490$, and a gap opens above this value. For $\sigma<1/4$ the gap also requires $\beta\le2\sigma$, equivalently $x\le4k-2$. For $\sigma\ge1/4$ this inequality is automatic.

For $1/7<\sigma<1/3$ the next three lower caps in the displayed definition of $f$ are those of \cite[Proposition 3.3]{V2}. On $1/3<\sigma<50/121$ the same proposition covers $\sigma/4<\beta<(25-39\sigma)/86$. The geometric lower restriction holds throughout the starting omission, and the width of this interval is $(50-121\sigma)/172$. Thus its endpoint is exactly $50/121$. These calculations describe the selected union up to the omitted boundary planes. We do not include the later envelope refinements of \cite{V2}.

\section{Verification of Lemma~\ref{numerical}}\label{app:check}
Run \texttt{python3 verify.py} in the ancillary directory
\texttt{anc} with Python 3.9 or later. The main checker,
\texttt{degree17.py}, proceeds as follows. The input
consists of a positive common denominator and the four lower triangles
of the integer numerators, of orders $111,126,111,93$. The following
checks use integers and rational numbers only. To regenerate the
matrices separately, see \texttt{anc/search/README.md}.

\subsection{Positivity} Work with the numerator. At each positive pivot $d$
let $v$ be the column below it and $C$ the remaining square block of
order $m$. Replace it by $C-\lfloor vv^{\mathsf T}/d\rfloor-mI$,
rounding entrywise. This is a lower bound in the semidefinite order
for the Schur complement since the rounding error has operator norm
at most $m$. Induction backwards from the last pivot proves positivity.
All $441$ pivots pass.

\subsection{The identity} Expand the left side of \eqref{unity} using
$v_{ce}(X_1,X_2,X_3)^{\mathsf T}A v_{ce}(-X_4,-X_5,-X_6)$
for each block before inserting the trace weight. In both contractions
we can count the lower off-diagonal twice. For the identity, interchanging
triples sends $S^2$ to $(X_4+X_5+X_6)^2$, equal to it modulo the
hyperplane equation. Subtract one.
Index the resulting permutation averages $[a]=\operatorname{Sym}X^a$
by decreasingly sorted exponents. If $a_1>a_2$, let $b=a-e_1$
and let $m$ be the multiplicity of $b_1$ in $b$. On the hyperplane,
\[
       m[a]=-\sum_{j=m+1}^6 [b+e_j].
\]
This follows by averaging $X^b\sum X_i$. The sorted terms on the
right are lexicographically smaller. Reducing the largest remaining
term each time leaves zero through degree $34$.

\subsection{Profiles} Write $P_i=4p_i-2$. For the monomial with index
$\alpha$ the profile is
\begin{equation}\label{monomials}
 \frac{\prod_i\alpha_i!}{64}
 \sum_{\lambda}
     \frac{K_{\lambda,\alpha}}{\prod_i(\lambda_i+3-i)!}
       \det[P_j^{\lambda_{4-i}+i-1}]_{i,j=1}^3 .
\end{equation}
Here $\lambda$ runs over partitions of $|\alpha|$ into at most three
parts, padded by zeros. To see this, insert the symbol
$\exp(\sum t_i X_i)$ in the alternant formula. Its denominator is
$64\prod_{i<j}(t_j-t_i)$. Expand the numerator by Cauchy--Binet and
divide the alternant in $t$ by its Vandermonde to obtain a Schur
polynomial. Its coefficient of $t^\alpha$ is $K_{\lambda,\alpha}$.
Writing $m=\alpha_1+\alpha_2$, the branching rule \cite[Chapter I,
\S5]{Mac} counts the interlacing second row $(j,m-j)$ with bottom
entry $\alpha_1$, giving
\[
 K_{\lambda,\alpha}=
 \big[1+\min(\lambda_1,m-\lambda_3)-
       \max(\lambda_2,m-\lambda_2,\alpha_1,\alpha_2)\big]_+ .
\]
In particular the constant profile is the Vandermonde in $P$ divided
by $128$. All coefficients in \eqref{monomials} become integers after
multiplication by $64\cdot20!$.

\subsection{Integration} Contract the profiles with the four matrices
and insert the weights. The integrand has degree at most $40$ and
reflection preserves it by parity. Use the five cells of
Appendix~\ref{sec:region} with the two extra inequalities in
Proposition~\ref{prop:shrink}. In $P$ coordinates a line
$f(\sigma)=(a-b\sigma)/d$ in that section gives the face
\[
 d(P_1+2)\ge(a-2b)(P_1+P_2+4)+4b .
\]
Enumerate vertices by triples of bounding planes. Cone from the first
vertex to all facets missing it, triangulating each such facet from
its first vertex to the edges missing that vertex. Lexicographic order
gives $3,5,6,8,8$ tetrahedra, reverse order $3,5,6,9,8$.
For vertices $v_0,\ldots,v_3$ of a tetrahedron in $P$, the integral of
$P^\beta$ with respect to $\dd P$ is
\[
 |\det(v_1-v_0,v_2-v_0,v_3-v_0)|
 \frac{\prod_i\beta_i!}{(|\beta|+3)!}
 [t^\beta]\prod_{j=0}^3(1-v_j\cdot t)^{-1}.
\]
This follows by integrating barycentric monomials. The final factor
is $2\cdot9!/64$ for reflection, normalization and change of variables.
Both orders (use \texttt{--reverse} for the second) give the strict
rational comparisons in the lemma.
\hfill$\square$

\paragraph{A second check.}
The separate program \texttt{crosscheck.py} certifies positivity by
a diagonally dominant residual, substitutes $X_6=-\sum_{i=1}^5 X_i$
in the identity, and integrates by the divergence theorem on the
faces of each cell. The ancillary README derives this recurrence.
The three runs agree on each of the five losses as rational numbers.
The exact fractions are in \texttt{reference.txt}.
For Section~\ref{sec:conclusion} both programs also integrate $h_1^2$
on each cell with and without the two extra faces.
Run either with \texttt{--exact} to print the fractions.
The driver \texttt{verify.py} compares all three runs and checks
the rounded entries and percentages.

\section{What a one-sided estimate would give}\label{sec:one}
The natural length in the approximate functional equation for $\zeta(\ts+it)^3$ is of order $T^{3/2}$, the square root of its analytic conductor. We ask for a one-sided mean-square bound below this length. For the argument here the only arithmetic equality needed is the short diagonal formula.
Suppose that for every window of Section~\ref{sec:tests}
and every $f\in C_c^\infty(\mathbb R^3)$ supported in $\sum x_i<3/2$,
\[
 \tag{$\mathcal U_3$}
 \limsup_{T\to\infty}\|P_f\|_T^2\le\int_\Om|Hf|^2\dd p .
\]
This is an additional hypothesis. For related approaches via ternary additive divisor sums see \cite{CGon,Ng}.

\begin{proposition}\label{prop:onesided}
Under $(\mathcal U_3)$, one has $\displaystyle\liminf_{T\to\infty} R(T)\ge 42(1-3^{-9})$.
\end{proposition}

\paragraph{Positivity on each side.}
Write $r(x)=\sum x_i$. By \eqref{pair-direct} the form
$Q_T=-K_T$ satisfies
\[
 \liminf Q_T(f,f)\ge0
 \quad\text{if }\operatorname{supp}f\subset\{r<3/2\}
 \quad\text{or }\operatorname{supp}f\subset\{r>3/2\}.
\]
The second assertion follows by reflecting all six coordinates.
Thus the row argument of Section~\ref{sec:shrink} applies within
each open half. Moreover if a row tends to zero against all tests
in its own half, it does so against any $g$. Indeed choose a smooth
cutoff $\chi$ supported in that half of the trace line and equal to
one near $r(\operatorname{supp}f)$. Replace $g(y)$ by
$\chi(r(y))g(y)$. The discarded term is supported away from
$\ell=r(x)-r(y)=0$, so \eqref{trace-rule} applies.

\paragraph{Two regroupings.}
To apply the deletion argument we only need to show that rows
tend to zero on the open patch
\[
 O=\{p\in\Om:p\notin[1/3,2/3]^3,\quad r(p)\ne3/2\}.
\]
As in Section~\ref{sec:defect}, work with real tensor products
on small boxes. At a point of $O$ choose a coordinate $a$
outside $[1/3,2/3]$ and a different coordinate $c\ne1/2$.
This is possible because the three coordinates are distinct.
Write $b$ for the remaining coordinate, and let $f,g,h$ be
supported near $a,b,c$, respectively.

Abbreviate tensor products by juxtaposition, write
$f^\vee(v)=f(1-v)$ and set $d_T(f,g,h)=Q_T(fgh,fgh)$.
Both sides below use exactly the six factors
$f,f^\vee,g,g^\vee,h,h^\vee$, so permutation gives
\[
 d_T(f,g,h)=Q_T(ff^\vee h,gg^\vee h).
\]
The two diagonal entries on the right are $d_T(f,f,h)$ and
$d_T(g,g,h)$ by the same symmetry. Both tests have traces near
$1+c$, so they lie in the same open half for sufficiently small boxes.

First, $d_T(f,f,f)=o(1)$ by the short diagonal formula or reflection,
since $3a<1$ or $3a>2$. Apply the displayed regrouping to
$d_T(f,h,f)$, keeping $f$ in the last slot. The two traces are
near $1+a\ne3/2$, and the first diagonal is $d_T(f,f,f)$.
The row argument gives $d_T(f,h,f)=o(1)$.

Next keep $h$ in the last slot. The first diagonal is now
$d_T(f,f,h)=d_T(f,h,f)=o(1)$, so $d_T(f,g,h)=o(1)$.
Finally the original tensor has trace near $a+b+c\ne3/2$.
The row argument in its own half, followed by the cutoff above,
proves the required vanishing against every test.

\paragraph{The loss.}
By \eqref{pair-direct}, $B_{T,\Om}$ has nonnegative lower limit
on the diagonal. Delete $O$ and test with $G_3$ from \eqref{target}.
The middle plane has zero volume in the model integral, the only
place where we now discard it. Thus
\[
 \liminf M_T\ge 42-9!\int_{\Om\cap[1/3,2/3]^3}h_1^2\dd p
       =42(1-3^{-9}).
\]
Indeed $p_i=(1+v_i)/3$ contributes $3^{-3}$ from volume and
$3^{-6}$ from the squared Vandermonde, and summing the windows as in
Section~\ref{sec:squares} completes the proof.
\hfill$\square$

Inside $[1/3,2/3]^3$, every triple of coordinates (even after reflecting any subset of factors via $v\mapsto1-v$) has sum in $[1,2]$, so neither strict short-diagonal inequality used to start this argument holds there.

\section*{Acknowledgments}
The author acknowledges GeWu SciLab for providing the collaborative research environment in which this project was developed. Bohrium's Large Knowledge Model (LKM) helped locate the work of Durkan and Page \cite{DP} on amplified moments.

\section*{Disclosure of automated assistance}
OpenAI GPT-6, GPT-6.2 Astra and GPT-6.3 Astra, Anthropic Claude Opus 5.5, Google's Gemini 4 Carbon, and Qwen4-Max and DeepSeek-V4.1-Flash in the GeWu research group assisted with this work. Their contributions included formulating and checking the multi-height and six-variable arguments, the arithmetic pairings and the one-sided comparison, searching for rational certificates, developing and testing the verification programs, checking the literature, and drafting and revising the manuscript.


\begin{thebibliography}{99}
\raggedright
\bibitem{BCR} S.~Bettin, V.~Chandee and M.~Radziwi\l\l, The mean square of the product of the Riemann zeta-function with Dirichlet polynomials, \emph{J. Reine Angew. Math.} \textbf{729} (2017), 51--79. \href{https://doi.org/10.1515/crelle-2014-0133}{doi:10.1515/crelle-2014-0133}.
\bibitem{Br} J.~Bronder, Reflection-reduced tiled Cholesky preconditioning, certified multi-height sixth-moment projection bounds up to sixteen heights, and a Laurent--Fourier universal ceiling, \href{https://hexagonmath.org/pdf/2612.04031v1}{Hexagon 2612.04031v1} (2026).
\bibitem{CFKRS} J.~B. Conrey, D.~W. Farmer, J.~P. Keating, M.~O. Rubinstein and N.~C. Snaith, Integral moments of $L$-functions, \emph{Proc. London Math. Soc.} (3) \textbf{91} (2005), 33--104. \href{https://doi.org/10.1112/S0024611504015175}{doi:10.1112/S0024611504015175}.
\bibitem{CG84} J.~B. Conrey and A.~Ghosh, On mean values of the zeta-function, \emph{Mathematika} \textbf{31} (1984), 159--161. \href{https://doi.org/10.1112/S0025579300010767}{doi:10.1112/S0025579300010767}.
\bibitem{CG92} J.~B. Conrey and A.~Ghosh, Mean values of the Riemann zeta-function, III, in \emph{Proceedings of the Amalfi Conference on Analytic Number Theory (Maiori, 1989)}, Univ. Salerno, Salerno, 1992, pp.~35--59.
\bibitem{CG} J.~B. Conrey and A.~Ghosh, A conjecture for the sixth power moment of the Riemann zeta-function, \emph{Int. Math. Res. Not.} \textbf{1998} (1998), no.~15, 775--780. \href{https://doi.org/10.1155/S1073792898000476}{doi:10.1155/S1073792898000476}.
\bibitem{CGon} J.~B. Conrey and S.~M. Gonek, High moments of the Riemann zeta-function, \emph{Duke Math. J.} \textbf{107} (2001), 577--604. \href{https://doi.org/10.1215/S0012-7094-01-10737-0}{doi:10.1215/S0012-7094-01-10737-0}.
\bibitem{CK} J.~B. Conrey and J.~P. Keating, Moments of zeta and correlations of divisor-sums: I, \emph{Philos. Trans. Roy. Soc. A} \textbf{373} (2015), 20140313. \href{https://doi.org/10.1098/rsta.2014.0313}{doi:10.1098/rsta.2014.0313}.
\bibitem{DP} B.~Durkan and T.~Page, Amplified moments of the Riemann zeta function, \href{https://arxiv.org/abs/2606.27323v2}{arXiv:2606.27323v2} (2026).
\bibitem{Fr} N.~Fraccaro, A lower bound for the sixth moment of the Riemann zeta function, \href{https://hexagonmath.org/2610.00634v1}{Hexagon 2610.00634v1} (2026).
\bibitem{V1} GeWu SciLab, Moduli with a common factor and the sixth moment of the Riemann zeta function, version 1, Zenodo (2026). \href{https://doi.org/10.5281/zenodo.24715917}{doi:10.5281/zenodo.24715917}.
\bibitem{V2} GeWu SciLab, A lower bound for the sixth moment of the Riemann zeta function, version 2, Zenodo (2026). \href{https://doi.org/10.5281/zenodo.24867587}{doi:10.5281/zenodo.24867587}.
\bibitem{Harper} A.~J. Harper, Sharp conditional bounds for moments of the Riemann zeta function, \href{https://arxiv.org/abs/1305.4618}{arXiv:1305.4618} (2013).
\bibitem{HS} W.~Heap and K.~Soundararajan, Lower bounds for moments of zeta and $L$-functions revisited, \emph{Mathematika} \textbf{68} (2022), 1--14. \href{https://doi.org/10.1112/mtk.12115}{doi:10.1112/mtk.12115}.
\bibitem{HB} D.~R. Heath-Brown, Fractional moments of the Riemann zeta-function, \emph{J. London Math. Soc.} (2) \textbf{24} (1981), 65--78. \href{https://doi.org/10.1112/jlms/s2-24.1.65}{doi:10.1112/jlms/s2-24.1.65}.
\bibitem{HY} C.~P. Hughes and M.~P. Young, The twisted fourth moment of the Riemann zeta function, \emph{J. Reine Angew. Math.} \textbf{641} (2010), 203--236. \href{https://doi.org/10.1515/CRELLE.2010.034}{doi:10.1515/CRELLE.2010.034}.
\bibitem{Ivic} A.~Ivi\'c, \emph{The Theory of Hardy's $Z$-Function}, Cambridge Tracts in Mathematics \textbf{196}, Cambridge University Press, Cambridge, 2013. \href{https://doi.org/10.1017/CBO9781139236973}{doi:10.1017/CBO9781139236973}.
\bibitem{KS} J.~P. Keating and N.~C. Snaith, Random matrix theory and $\zeta(1/2+it)$, \emph{Comm. Math. Phys.} \textbf{214} (2000), 57--89. \href{https://doi.org/10.1007/s002200000261}{doi:10.1007/s002200000261}.
\bibitem{Mac} I.~G. Macdonald, \emph{Symmetric Functions and Hall Polynomials}, 2nd ed., Oxford University Press, Oxford, 1995.
\bibitem{MV} H.~L. Montgomery and R.~C. Vaughan, Hilbert's inequality, \emph{J. London Math. Soc.} (2) \textbf{8} (1974), 73--82. \href{https://doi.org/10.1112/jlms/s2-8.1.73}{doi:10.1112/jlms/s2-8.1.73}.
\bibitem{Ng} N.~Ng, The sixth moment of the Riemann zeta function and ternary additive divisor sums, \emph{Discrete Anal.} (2021), Paper No.~6, 60 pp. \href{https://doi.org/10.19086/da.22057}{doi:10.19086/da.22057}.
\bibitem{OK} C.~O'Neill, M.~Kirkby, Astra and Fable, An improved lower bound for the sixth moment of the Riemann zeta function, \href{https://charlesponeill.com/maths-releases/zeta-sixth-moment/}{authors' preprint} (24 November 2026).
\bibitem{Page} T.~Page, Unconditional lower bounds for the sixth and eighth moments of the Riemann zeta function, \emph{J. Number Theory} \textbf{280} (2026), 318--369. \href{https://doi.org/10.1016/j.jnt.2025.08.017}{doi:10.1016/j.jnt.2025.08.017}.
\bibitem{RS} M.~Radziwi\l\l\ and K.~Soundararajan, Continuous lower bounds for moments of zeta and $L$-functions, \emph{Mathematika} \textbf{59} (2013), 119--128. \href{https://doi.org/10.1112/S0025579312001088}{doi:10.1112/S0025579312001088}.
\bibitem{Ram} K.~Ramachandra, Some remarks on the mean value of the Riemann zeta-function and other Dirichlet series, II, \emph{Hardy-Ramanujan J.} \textbf{3} (1980), 1--24. \href{https://doi.org/10.46298/hrj.1980.88}{doi:10.46298/hrj.1980.88}.
\bibitem{Sound95} K.~Soundararajan, Mean-values of the Riemann zeta-function, \emph{Mathematika} \textbf{42} (1995), 158--174. \href{https://doi.org/10.1112/S0025579300011438}{doi:10.1112/S0025579300011438}.
\bibitem{Sound09} K.~Soundararajan, Moments of the Riemann zeta function, \emph{Ann. of Math.} (2) \textbf{170} (2009), 981--993. \href{https://doi.org/10.4007/annals.2009.170.981}{doi:10.4007/annals.2009.170.981}.
\end{thebibliography}
\end{document}